\documentclass[11pt]{article}
\usepackage[margin=1in]{geometry}
\usepackage{amsmath,amssymb,amsthm}
\usepackage[hidelinks]{hyperref}
\newtheorem{theorem}{Theorem}
\newtheorem{lemma}[theorem]{Lemma}
\newtheorem*{conjecture}{Conjecture}
\newcommand{\TA}{M_{\mathrm{TA}}}
\newcommand{\graph}{\Gamma}
\title{Asymptotically Tight Bound for Traceability Codes of General Strength}
\author{Hong-Bin Chen\footnote{Department of Applied Mathematics, National Chung Hsing University, Taichung 40249, Taiwan.\\ Email: andanchen@gmail.com}}
\date{}

\begin{document}
\maketitle

\begin{abstract}
A \(t\)-traceability code identifies a member of any coalition of at
most \(t\) users by comparing its codewords with a descendant of the
coalition. Blackburn, Etzion and Ng asked whether a \(q\)-ary code of
this kind, of fixed length \(n\), has size \(O_{n,t}(q^{\lceil n/t^2\rceil})\).
We prove this bound for every \(n\) and \(t\) by applying the Erd\H{o}s--Rado sunflower bound.
\end{abstract}

\section{Introduction}
Traceability codes arose in the study of traitor tracing by Chor, Fiat
and Naor~\cite{CFN}. Suppose that each user receives a copy of a word
with an identifying symbol at each of \(n\) coordinates. A coalition
can produce a new word by choosing, independently at each coordinate,
one of the symbols available to its members. How many users can be
accommodated if every codeword nearest to the resulting word must
belong to the coalition? This requirement gives a tracing rule using
only Hamming distance. Its connection with frameproof codes and the
identifiable parent property is studied by Staddon, Stinson and
Wei~\cite{SSW}.

Let \([q]=\{1,\ldots,q\}\) and let \(C\subseteq[q]^n\). For a nonempty
coalition \(Y\subseteq C\), a \emph{descendant} of \(Y\) is a word
\(z\in[q]^n\) such that \(z_i\in\{y_i:y\in Y\}\) at each coordinate
\(i\in[n]\). Write \(\operatorname{agr}(u,v)=|\{i:u_i=v_i\}|\).
The code \(C\) is a \emph{\(t\)-traceability} code if, for each \(Y\) with
\(1\le |Y|\le t\), each descendant \(z\) of \(Y\), and each
\(x\in C\setminus Y\), there is a \(y\in Y\) for which
\[
           \operatorname{agr}(y,z)>\operatorname{agr}(x,z).
\]
We denote the maximum cardinality of such a code by \(\TA(n,q,t)\).

A sufficient condition for traceability comes from error-correcting
codes~\cite{CFN,SSW}. Put \(s=\lceil n/t^2\rceil\). If distinct
codewords agree in at most \(s-1\) coordinates, an outsider agrees
with a descendant in at most \(t(s-1)\) coordinates. Some coalition
member agrees in at least \(\lceil n/t\rceil>t(s-1)\). Thus a
Reed--Solomon code~\cite{RS} of dimension \(s\) supplies \(q^s\)
users when \(q\) is a prime power at least \(n\). Jin and
Blaum~\cite{JB} studied the role of the distance condition for linear
MDS codes. For arbitrary traceability codes, additional agreements
between codewords can be compatible with tracing. This leaves open
the possibility that a code of small minimum distance might give a
larger exponent of \(q\).

Blackburn, Etzion and Ng~\cite{BEN} proved that the exponent
\(\lceil n/4\rceil\) is optimal at strength $t=2$ and asked whether
the exponent supplied by the distance construction is optimal at
every strength $t$. We state their conjecture as follows.

\begin{conjecture}[Blackburn--Etzion--Ng {\cite{BEN}}]
For each fixed \(n\ge1\) and \(t\ge2\), there is a constant \(c(n,t)\)
such that \(\displaystyle \TA(n,q,t)\le c(n,t)q^{\lceil n/t^2\rceil}\) for all \(q\).
\end{conjecture}

The same problem appears as Question~3 in the authors' preprint.
The leading constant already presents a separate extremal problem at
$t=2$ as Question 3 in \cite{BEN}. For $n=4$, Owen and Ng~\cite{ON} obtained the upper
bound \(4q-3\). Chen and Chen~\cite{CC} refined the distance criterion
by accounting for intersections of codewords, and used resolvable
affine planes to show that \(\TA(4,q,2)=3q\) whenever \(3\mid q\).
These examples show how the arrangement of agreements can affect the
size even when the exponent is known.

For arbitrary length $n$, Shangguan, Ma and Ge~\cite{SMG} established
the conjectured upper bound at strength $t=3$. For $t=4$, Chang and
Hsu~\cite[Theorems~5 and~6]{CH} developed lemmas that increase the
minimum distance after deleting codewords. They obtained an upper
bound at general strength under a minimum-distance hypothesis and
verified the conjecture for $t=4$.
We prove the conjecture for general strength by showing the following bound.
\begin{theorem}\label{thm:main}
For fixed positive integers \(n\) and \(t\ge2\), set
\(s=\lceil n/t^2\rceil\) and \(k=n-s\). For every positive integer \(q\),
\[
 \TA(n,q,t)\ \le\
 \binom ns k!\bigl((t-1)k+1\bigr)^k\,q^s .
\]
As \(q\) tends to infinity through the positive integers,
\(\TA(n,q,t)=\Theta_{n,t}(q^s)\).
\end{theorem}

The central point of the proof is to control which coalition
members score simultaneously.  We apply the
Erd\H{o}s--Rado sunflower lemma~\cite{ER} within the fibres of the
coordinate projections. A counting argument gives one outsider \(x\)
for which every projection on \(s\) coordinates extends to a sunflower
containing \(x\). After fixing the kernels we may choose one word
from each sunflower so that, wherever no member agrees with \(x\),
the symbol supplied by a member scores for that member alone.

A \emph{sunflower} of size \(m\ge2\) consists of \(m\) distinct sets
whose pairwise intersections are all the same set, called its
\emph{kernel}. The kernel may be empty.

\begin{lemma}[Sunflower bound, Erd\H{o}s--Rado {\cite{ER}}]\label{lem:sunflower}
Let \(r\ge0\) and \(m\ge2\) be integers. Any family of more than
\(r!(m-1)^r\) distinct \(r\)-element sets contains a sunflower of
size \(m\).
\end{lemma}

\section{Sunflowers through a prescribed word}

Regard \(x=(x_1,\ldots,x_n)\) as the function \(i\mapsto x_i\) on
\([n]\). Its graph is the set
\[
 \graph(x)=\{(i,x_i):i\in[n]\}\subseteq[n]\times[q].
\]
There is one point in each coordinate column. For any two words
\(x,y\), a point belongs to both graphs precisely when the two words
have the same symbol in that column. Thus
\(\lvert\graph(x)\cap\graph(y)\rvert=\operatorname{agr}(x,y)\).

Let \(B\) be the kernel of a sunflower of word graphs. We call its
projection onto the coordinate set the \emph{support} of the sunflower:
\[
 A=\{i\in[n]:(i,\alpha)\in B\text{ for some }\alpha\in[q]\}.
\]
If \(\graph(x)\) is a member of the sunflower, then \(B=\{(i,x_i):i\in A\}\).
For every other member \(\graph(y)\), the identity
\(\graph(x)\cap\graph(y)=B\) gives \(A=\{i:x_i=y_i\}\).
Thus the support records precisely the columns in which any two
distinct members agree.

For example, relabel the alphabet as \(\{0,1,2\}\) and take
\(x=0111\), \(y=0102\), and \(w=0120\). Reading the entries marked
\(x\) in Figure~\ref{fig:word-graphs} from left to right gives
\(\graph(x)=\{(1,0),(2,1),(3,1),(4,1)\}\). All three words agree
in columns 1 and 2, and their symbols are pairwise distinct in each
of columns 3 and 4. Consequently every pair of graphs intersects in
the same kernel \(\{(1,0),(2,1)\}\). Its coordinate support is
\(A=\{1,2\}\), so each of \(y,w\) agrees with \(x\) exactly
\(\lvert A\rvert=2\) times.

\begin{figure}[ht]
\centering
\begingroup
\renewcommand{\arraystretch}{1.18}
\setlength{\tabcolsep}{10pt}
\begin{tabular}{c|cccc}
 & \multicolumn{4}{c}{Coordinate \(i\)}\\
Symbol & 1 & 2 & 3 & 4\\ \hline
2 & & & \(w\) & \(y\)\\
1 & & \(x,y,w\) & \(x\) & \(x\)\\
0 & \(x,y,w\) & & \(y\) & \(w\)
\end{tabular}
\endgroup
\caption{Graphs of three words on a common coordinate--symbol grid.
A label marks membership of the corresponding point in that word's
graph. The two cells containing all three labels form the kernel.}
\label{fig:word-graphs}
\end{figure}

For \(S\subseteq[n]\), let \(v|_S\) denote the restriction of a word
\(v\) to the coordinates in \(S\). The \emph{fibre} of a prescribed
tuple \(\tau\in[q]^S\) under this restriction is
\[
 C(S,\tau)=\{v\in C:v|_S=\tau\}.
\]
Fix \(m\ge2\). A word \(v\in C(S,\tau)\) is \emph{good in this fibre}
if \(\graph(v)\) is a member of an \(m\)-member sunflower of graphs
of words in \(C(S,\tau)\). Otherwise, we say that \(v\) is \emph{bad in this fibre}.

For example, take \(C=\{x,y,w\}\) from Figure~\ref{fig:word-graphs}
and \(m=3\). Prescribing \(0\) at coordinate \(1\) gives the fibre
\(C(\{1\},0)=\{x,y,w\}\). All three words are good there, since their
graphs form the sunflower shown in the figure. Prescribing \(1\) at
coordinate \(3\) gives \(C(\{3\},1)=\{x\}\). Thus the same word
\(x=0111\) is bad in this second fibre since it has no two other words
there with which to form a three-member sunflower. The following crucial lemma
finds one word that is good in its fibre for every choice of \(s\)
coordinates.

\begin{lemma}\label{lem:fibre}
Let \(1\le s\le n\), \(k=n-s\) and \(m\ge2\).
If a code \(C\subseteq[q]^n\) has more than
\(\displaystyle\binom ns q^s k!(m-1)^k\) words, there exists \(x\in C\)
with the following property. For every \(s\)-set \(S\subseteq[n]\)
there is an \(m\)-member sunflower of word graphs from \(C\)
having \(\graph(x)\) as a member and containing
\(\{(i,x_i):i\in S\}\) in its kernel.
\end{lemma}

\begin{proof}
Fix an \(s\)-set \(S\) and \(\tau\in[q]^S\). From the graph of each
bad word in the fibre \(C(S,\tau)\), delete the same \(s\) points
\(\{(i,\tau_i):i\in S\}\). The resulting \(k\)-sets are distinct. If there were more
than \(k!(m-1)^k\) such sets, the sunflower bound in Lemma~\ref{lem:sunflower} with \(r=k\) would give a
sunflower of size \(m\) among them. Restoring the deleted points
adds them to its kernel, so the corresponding bad words would
themselves form a sunflower in \(C(S,\tau)\), a contradiction to the definition of bad words.

There are \(\displaystyle \binom ns q^s\) choices of \((S,\tau)\). The union of
their bad-word sets therefore has size at most
\(\displaystyle\binom ns q^s k!(m-1)^k\). By hypothesis we can choose \(x\in C\)
outside this union. For every \(s\)-set \(S\), the word \(x\) is
good in \(C(S,x|_S)\). All members of its witnessing sunflower agree
with \(x\) on \(S\), so its kernel contains every \((i,x_i)\) with
\(i\in S\), as required.
\end{proof}

\section{A coalition with disjoint petals}

\begin{proof}[Proof of Theorem~\ref{thm:main}]
When \(s=n\), the upper bound follows immediately from \(|C|\le q^n\).

Consider the case \(s<n\). Set \(m=(t-1)k+2\) and suppose that \(C\) exceeds
the asserted upper bound. Choose \(x\) as in Lemma~\ref{lem:fibre}.
Let \(L\) be the maximum size of the support among all
\(m\)-member sunflowers containing \(\graph(x)\) in the code. By the lemma,
\(L\ge s\).

Choose a sunflower whose support \(A_1\) has size \(L\). Repeatedly
choose another sunflower through \(\graph(x)\), up to \(t\) choices
in total, until their supports cover all coordinates. While at least
\(s\) uncovered coordinates remain, prescribe \(s\) of them and use
Lemma~\ref{lem:fibre} to find the next sunflower. If between one and
\(s-1\) remain, include them all in an \(s\)-set and use the same
lemma. Write \(A_1,\ldots,A_h\) for the chosen supports and
\(K=|\bigcup_{j=1}^h A_j|\). Note that all chosen supports have size at least
\(s\) and at most \(L\). Then we have either \(K=n\), or \(h=t\) and
\[
                         K\ge L+(t-1)s .
\]

From the \(j\)-th sunflower, we want to choose a word \(y_j\ne x\) whose
noncentral points \(\graph(y_j)\setminus\graph(x)\) avoid all such
points of earlier choices. Indeed the \(m-1\) alternatives have
pairwise disjoint sets of noncentral points, since every one
intersects \(\graph(x)\) exactly in the kernel. On the other hand, the earlier choices
together have at most \((j-1)k\) noncentral points. As
\(m-1=(t-1)k+1>(j-1)k\), such a word $y_j$ exists. Moreover, each alternative has at least one noncentral point
because its word differs from \(x\). This also makes the selected
words distinct. They agree with \(x\) on exactly their respective
supports. Outside the union of the supports their symbols are
pairwise distinct at every coordinate.

Take the symbol of \(x\) on the union of the supports. This already
gives \(x\) exactly \(K\) agreements, and gives \(y_j\) exactly
\(|A_j|\) agreements there. If \(K=n\), then \(x\) itself is a
descendant of the selected coalition and contradicts traceability.
Otherwise, there are \(t\) members. Each member can supply a further
\(K-|A_j|\ge K-L\ge(t-1)s\) symbols without exceeding the score of
\(x\). Since \(n\le t^2s\) and \(K\ge ts\), we have
\[
                         n-K\le t(t-1)s .
\]
Assign the \(n-K\) remaining coordinates among the \(t\) members with
at most \((t-1)s\) assigned to each, and use the assigned member's
symbol. At each such coordinate exactly that member scores. The
resulting descendant has agreement at most \(K\) with every member
and exactly \(K\) with the outsider \(x\). This contradicts
traceability and proves the upper bound.

For the matching lower bound, let \(Q\) be the largest power of two
at most \(q\). For sufficiently large \(q\) we have \(Q\ge n\).
Evaluate every polynomial over \(\mathbb F_Q\) of degree less than
\(s\) at \(n\) distinct points, and embed the field alphabet in
\([q]\). The resulting \(Q^s\) words have pairwise agreement at most
\(s-1\). Against any descendant of a coalition of size at most \(t\),
an outsider therefore scores at most \(t(s-1)\). Some coalition
member scores at least \(\lceil n/t\rceil>t(s-1)\) since
\(n>t^2(s-1)\). This gives a \(t\)-traceability code with
\(Q^s\ge(q/2)^s\) words.
\end{proof}

\section{Concluding remarks}
There is also a constant \(C_n\) depending on length alone such that
\(\TA(n,q,t)\le C_nq^{\lceil n/t^2\rceil}\) for all \(t\ge2\).
For \(n\ge2\), take the maximum of the upper-bound coefficients in
Theorem~\ref{thm:main} over \(2\le t\le n\). Every \(t\)-traceable code
with \(t>n\) is \(n\)-traceable, and both exponents equal one. At
length one take \(C_1=1\).

For each fixed \(n,t\), put \(s=\lceil n/t^2\rceil\). A finer
extremal problem is to determine the asymptotic upper coefficient
\[
 \lambda(n,t)=\limsup_{q\to\infty}\frac{\TA(n,q,t)}{q^s}.
\]
Theorem~\ref{thm:main} shows that this quantity is finite, and the
polynomial construction over prime-power alphabets gives
\(\lambda(n,t)\ge1\). One may also ask whether the normalized size
converges as \(q\) ranges over all positive integers.

Even within one range \((s-1)t^2<n\le st^2\), lengths with the same
exponent give distinct extremal problems. For example, at
$t=2$ and $n=3$, Blackburn, Etzion and Ng~\cite{BEN} construct codes
with \(3(q-1)/2\) words for odd \(q\), and Chen and Chen~\cite{CC}
prove that this size is optimal.
At $t=2$ and $n=4$, Chen and Chen~\cite{CC} obtain
\(\TA(4,q,2)=3q\) for \(3\mid q\). Since a code embeds in any larger
alphabet, \(\TA(n,q,2)\) is nondecreasing in \(q\). As a consequence, we have 
\[
 \lim_{q\to\infty}\frac{\TA(3,q,2)}{q}=\lambda(3,2)=\frac32,
 \qquad
 \lim_{q\to\infty}\frac{\TA(4,q,2)}{q}=\lambda(4,2)=3.
\]
Both examples have exponent one and the endpoint \(n=t^2\) is of
particular interest as the largest length with that exponent.
The coefficient question applies equally to every higher exponent. 

\section*{Declaration of generative AI use}
The author used OpenAI's Codex in the research and preparation of this manuscript. Codex assisted in developing the application of the Erd\H{o}s--Rado sunflower lemma to the coordinate--symbol graphs of traceability codes. The author has personally verified the complete proof. The author takes full responsibility for the content of the paper.

\end{document}